\documentclass[a4paper,reqno,11pt]{amsart}

\usepackage[T1]{fontenc}
\usepackage{lmodern}
\usepackage{amsmath,amssymb,amsthm,mathrsfs}
\usepackage{mathtools}
\usepackage{graphicx}
\usepackage{tikz}
\usepackage{placeins}
\usepackage{hyperref}
\hypersetup{colorlinks=false,pdfborder={0 0 0}}
\numberwithin{equation}{section}
\newtheorem{theorem}{Theorem}[section]
\newtheorem{proposition}[theorem]{Proposition}
\newtheorem{lemma}[theorem]{Lemma}
\theoremstyle{remark}
\newtheorem{example}[theorem]{Example}
\newtheorem{remark}[theorem]{Remark}

\makeatletter
\let\oldtocsection=\tocsection
\renewcommand{\tocsection}[3]{%
  \oldtocsection{#1}{#2}{\textbf{#3}}%
}
\let\oldtocsubsection=\tocsubsection
\renewcommand{\tocsubsection}[3]{%
  \oldtocsubsection{#1}{#2}{\hspace*{0.25em}#3}%
}
\makeatother

\makeatletter
\renewcommand{\@bibtitlestyle}{%
  \begingroup
  \let\@tocwrite\@gobbletwo
  \section*{\refname}%
  \endgroup
}
\makeatother

\newcommand{\R}{\mathbb R}
\newcommand{\HH}{\mathcal H^1}
\newcommand{\D}{\mathrm D}
\newcommand{\dist}{\operatorname{dist}}
\newcommand{\per}{\operatorname{per}}
\newcommand{\Leb}{\operatorname{Leb}}

\usepackage{booktabs}

\title[Counterexamples to the modified Weyl--Berry conjecture]
{Counterexamples to the modified Weyl--Berry conjecture on simply connected fractal drums}
\author{Yoshiyuki Endo} 
\makeatletter
\g@addto@macro\@setauthors{%
  \par\vspace{6pt}
  \begin{center}
    \scriptsize
    Graduate School of Mathematics,\\
    Nagoya University, Nagoya, Japan\\[2pt]
    \texttt{endo.yoshiyuki.e2@s.mail.nagoya-u.ac.jp}\\[6pt]
    and\\[6pt]
    Institute for Dynamical Systems,\\
    Faculty 3 -- Mathematics and Computer Science,\\
    University of Bremen, Bremen, Germany\\[2pt]
    \texttt{endo@uni-bremen.de}
  \end{center}
}
\makeatother
\begin{document}

\begin{abstract}
We disprove the universal second-term formula of the modified Weyl--Berry conjecture for simply connected planar domains, resolving a problem left open by Lapidus and Pomerance in 1996.
For every prescribed Minkowski dimension strictly between one and two, we construct two bounded Jordan domains of equal area whose boundaries have Hausdorff dimension one and identical interior and full Minkowski dimensions and contents, with the contents being positive and finite, but whose second spectral coefficients are different.
The construction combines the square--rectangle comparison of Lapidus and Pomerance, as extended by Pollack and Pomerance, with a spectral stability theorem for rectangular sprays connected by thin passages.
This theorem shows that the second spectral coefficient is preserved after accounting for the change in area.
\end{abstract}
\maketitle

\begingroup
\small
\tableofcontents
\endgroup

\section{Introduction}\label{sec:intro}
The modified Weyl--Berry conjecture concerns the relation between the geometry of a fractal boundary and the second term in the asymptotic distribution of Dirichlet eigenvalues.
Although the conjectured universal second-term formula was disproved by Lapidus and Pomerance in 1996, they left open its validity for simply connected planar domains~\cite[p.~169]{LP96}.
In this paper, we resolve this problem in the negative, even within the class of Jordan domains.

For a non-empty bounded open set $U\subset\R^2$, we let $-\Delta_U^{\D}$ denote the Dirichlet Laplacian $-\Delta\coloneqq -\sum_{i=1}^2\partial_{x_i}^2$ on $U$, defined by the quadratic form $u\mapsto\int_U\|\nabla u\|^2\,dx$ with form domain $H_0^1(U)$.
Its eigenvalues, repeated according to multiplicity, are denoted by $0<\lambda_1^{\D}(U)\le\lambda_2^{\D}(U)\le\cdots$.
We write
\[
 N_{\D}(\lambda;U)
 \coloneqq \#\{k\ge1:\lambda_k^{\D}(U)\le\lambda\}
\]
for the associated eigenvalue counting function.
Throughout, $|A|\coloneqq \Leb_2(A)$ denotes the two-dimensional Lebesgue measure of a measurable set $A$, and $\|x\|$ denotes the Euclidean norm of $x\in\mathbb C^2$.
A domain means a non-empty connected open set.
Weyl's classical law of 1911--1912~\cite{Wey11,Wey12}, valid for arbitrary non-empty bounded open sets in the Dirichlet case~\cite{BS70}, gives
\[
 N_{\D}(\lambda;U)\sim\frac{|U|}{4\pi}\lambda
\]
as $\lambda\to\infty$.

In his 1966 paper~\cite{Kac66}, Kac asked the celebrated question ``Can one hear the shape of a drum?'', namely whether the spectrum of the Dirichlet Laplacian determines a planar domain up to congruence.
A related question is which geometric quantities determine the asymptotic distribution of the eigenvalues.
For sufficiently regular boundaries, the second term in the counting function, when available, is proportional to the boundary length.
In 1979, Berry~\cite{Ber79} proposed a corresponding spectral expansion for fractal boundaries in terms of Hausdorff dimension.
Brossard and Carmona~\cite{BC86} disproved this proposal in 1986 and identified Minkowski geometry as relevant to the spectral asymptotics.
Lapidus~\cite{Lap91} established sharp remainder estimates in terms of Minkowski dimension and formulated the modified Weyl--Berry conjecture in 1991.
Lapidus and Pomerance~\cite{LP93} proved the conjecture for one-dimensional fractal strings in 1993.
Subsequently, by investigating the converse of this result, Lapidus and Maier~\cite{LM95} obtained a characterization of the Riemann hypothesis in terms of inverse spectral problems for fractal strings.

To state the conjecture, we recall the relevant geometric quantities.
We write $\dist(x,E)$ for the Euclidean distance from $x$ to a non-empty set $E\subset\R^2$.
For $\varepsilon>0$, we set
\[
 E_\varepsilon\coloneqq\{x\in\R^2:\dist(x,E)<\varepsilon\},\qquad
 U_{-\varepsilon}\coloneqq U\cap(\partial U)_\varepsilon.
\]
For $D\in[0,2]$, the interior (relative to $U$) and full Minkowski contents of $\partial U$ are defined by
\[
 \begin{aligned}
 \mathcal M(D;\partial U)
   &\coloneqq \lim_{\varepsilon\downarrow0}
       \varepsilon^{D-2}|U_{-\varepsilon}|,\\
 \mathcal M^{\mathrm{full}}(D;\partial U)
   &\coloneqq \lim_{\varepsilon\downarrow0}
       \varepsilon^{D-2}|(\partial U)_\varepsilon|,
 \end{aligned}
\]
whenever these limits exist.
For a non-empty bounded set $E\subset\R^2$, its Minkowski dimension is defined by
\[
 \dim_{\mathrm M}(E)
 \coloneqq 2-\lim_{\varepsilon\downarrow0}
       \frac{\log|E_\varepsilon|}{\log\varepsilon},
\]
and the interior Minkowski dimension of $\partial U$ by
\[
 \dim_{\mathrm M}(\partial U;U)
 \coloneqq 2-\lim_{\varepsilon\downarrow0}
       \frac{\log|U_{-\varepsilon}|}{\log\varepsilon},
\]
whenever the respective limits exist.
A boundary is called Minkowski measurable if its full Minkowski content at its Minkowski dimension exists and is positive and finite.
The same terminology applies to the interior Minkowski content and dimension.

In the planar setting, the modified Weyl--Berry conjecture as stated in~\cite[(1.2)]{LP96} predicts that, for $1<D<2$ and $0<\mathcal M(D;\partial U)<\infty$,
\begin{equation}\label{eq:modified-WB}
 N_{\D}(\lambda;U)
 =\frac{|U|}{4\pi}\lambda
 -c_{2,D}\mathcal M(D;\partial U)
      \lambda^{D/2}+o(\lambda^{D/2})
\end{equation}
as $\lambda\to\infty$, where $c_{2,D}>0$ is independent of $U$.
The conjecture uses the interior, rather than full, Minkowski content.
Whenever
\[
 N_{\D}(\lambda;U)=\frac{|U|}{4\pi}\lambda
 +c_U\lambda^{D/2}+o(\lambda^{D/2})
\]
as $\lambda\to\infty$, we call $c_U$ the second spectral coefficient at order $\lambda^{D/2}$.

In 1996, Lapidus and Pomerance~\cite{LP96} disproved formula~\eqref{eq:modified-WB} by constructing two families of counterexamples.
The first is based on sprays of squares and rectangles \cite[Sections~2--4]{LP96}.
A spray is a disjoint union of scaled copies of a fixed open set, called the generator.
The open sets in this family are disconnected.
The second family consists of open discs from which countable closed sets are removed~\cite[Sections~5--6]{LP96}.
These open sets are connected but not simply connected.
Pollack and Pomerance~\cite[Section~4]{PP19} subsequently showed in 2019 that the square--rectangle comparison yields counterexamples for every $D\in(1,2)$.

The question left open in~\cite[p.~169]{LP96} is whether formula~\eqref{eq:modified-WB} holds for simply connected planar domains.
Our main theorem answers this question in the negative by constructing counterexamples within the class of Jordan domains, that is, bounded planar domains whose boundaries are simple closed curves.
We write $\dim_{\mathrm H}$ for Hausdorff dimension.

\begin{theorem}[Jordan-domain counterexamples]\label{thm:main}
For every $D\in(1,2)$, there exist bounded domains $\Omega_1,\Omega_2\subset\R^2$ satisfying the following properties.
\begin{enumerate}
\item\label{prop:main-jordan}
Both $\partial\Omega_1$ and $\partial\Omega_2$ are simple closed curves, and
\[
 \dim_{\mathrm H}(\partial\Omega_1)
 =\dim_{\mathrm H}(\partial\Omega_2)=1.
\]

\item\label{prop:main-area}
We have $|\Omega_1|=|\Omega_2|$.

\item\label{prop:main-minkowski}
For each $i=1,2$, we have
\[
 \dim_{\mathrm M}(\partial\Omega_i;\Omega_i)
 =\dim_{\mathrm M}(\partial\Omega_i)=D,
\]
and
\[
 \begin{aligned}
 0&<\mathcal M(D;\partial\Omega_1)
   =\mathcal M(D;\partial\Omega_2)\\
  &=\mathcal M^{\mathrm{full}}(D;\partial\Omega_1)
   =\mathcal M^{\mathrm{full}}(D;\partial\Omega_2)<\infty.
 \end{aligned}
\]

\item\label{prop:main-spectrum}
There exist constants $c_1<c_2<0$ such that, for each $i=1,2$,
\[
 N_{\D}(\lambda;\Omega_i)
 =\frac{|\Omega_i|}{4\pi}\lambda
 +c_i\lambda^{D/2}+o(\lambda^{D/2})
\]
as $\lambda\to\infty$.
\end{enumerate}
\end{theorem}

Thus, even among Jordan domains, the second spectral coefficient is not determined by the area of the domain together with the Hausdorff dimension and the interior and full Minkowski dimensions and contents of its boundary.
In particular, neither simple connectedness nor the Jordan property restores the universal formula \eqref{eq:modified-WB}.
The proof of Theorem~\ref{thm:main} is given in Section~\ref{sec:jordan-domains}.
The domains constructed in the proof are illustrated in Figures~\ref{fig:jordan-square} and~\ref{fig:jordan-rectangle}.

The main idea of the proof is to change the topology of the disconnected sprays (see Figure~\ref{fig:disconnected-spray}) while preserving their second spectral coefficients and interior Minkowski contents.
We use the rectangular generators of Lapidus and Pomerance, arrange their scaled copies, which we call rooms, in blocks, and connect them by thin rectangular passages.
We call the openings in the room boundaries through which the passages connect the rooms windows.

In Theorem~\ref{thm:stability}, we consider a bounded spray $\mathcal R$ with a fixed rectangular generator and scaling sequence $\ell_j=j^{-1/D}(1+o(1))$ as $j\to\infty$, where $1<D<2$.
Under the hypotheses of that theorem, including summability of the passage side lengths and convergence to zero of the total window lengths on the rooms relative to the room scales, the resulting open set $\Omega$ satisfies
\[
 N_{\D}(\lambda;\Omega)-\frac{|\Omega|}{4\pi}\lambda
 =N_{\D}(\lambda;\mathcal R)-\frac{|\mathcal R|}{4\pi}\lambda
  +o(\lambda^{D/2})
\]
as $\lambda\to\infty$.
In particular, the second spectral coefficient of a spray, whenever it exists at this order, is preserved by these connections after accounting for the added area.
The estimate follows from Dirichlet--Neumann bracketing and convergence of the mixed boundary eigenvalues on the rescaled rooms as their windows shrink.

For the disconnected sprays, Lapidus and Pomerance expressed the second spectral coefficient in terms of the generator's spectral zeta function~\cite[Theorem~3.2]{LP96} and discussed scaling sequences asymptotic to a power law~\cite[Remark~3.3]{LP96}.
For a rectangle $G$, we define its spectral zeta function by
\[
 \zeta_G(z)\coloneqq \sum_{k=1}^\infty(\lambda_k^{\D}(G))^{-z},
 \qquad \operatorname{Re}z>1,
\]
with $\zeta_G$ also denoting its meromorphic continuation.
Combining the stability result with the square--rectangle comparison in \cite{LP96,PP19} preserves the difference between the second spectral coefficients of the two sprays.

The geometric part of the proof is to arrange the blocks and their connections so that the resulting sets are bounded and their boundaries are Jordan curves.
The interior parallel volumes retain their leading terms, while the exterior parallel volumes are $o(\varepsilon^{2-D})$ as $\varepsilon\downarrow0$.
This yields equality of the interior and full Minkowski contents.
A further finite area correction makes the areas of the two domains equal without changing their second spectral coefficients or Minkowski contents.

The construction of connected fractal drums and the use of Dirichlet--Neumann bracketing have precedents.
Caetano~\cite[Section~3]{Cae91} constructed connected planar domains with second-order spectral asymptotics not of power-law form. The upper interior Minkowski contents of his examples at the relevant dimension are zero or infinite \cite[Introduction]{Cae91}.
Here upper Minkowski contents use limit superiors instead of limits.
Fleckinger-Pell\'e and Vassiliev~\cite[Section~II.A]{FV93} connected initially separated pieces by small cuts and derived spectral inequalities for the resulting domain.
Chen and Sleeman studied spectral asymptotics on fractal domains~\cite{CS95} and subsequently obtained bounds associated with the weak Weyl--Berry conjecture for certain connected domains satisfying a cut condition~\cite[Section~3]{CS98}.
Fraenkel~\cite[Sections~2.1--2.2]{Fra79} used rooms-and-passages domains bounded by rectifiable Jordan curves to illustrate the failure of Sobolev embedding theorems.
Hempel, Seco and Simon~\cite{HSS91} investigated the essential spectrum of the Neumann Laplacian on such domains.
Brown, Evans and Wood~\cite[Section~3]{BEW13} used Dirichlet--Neumann bracketing to estimate spectral remainders for rooms-and-passages domains with exponentially decreasing room sizes.
Our stability result identifies conditions under which the connections leave the second spectral coefficient unchanged.

Other related work includes renewal-theoretic spectral asymptotics for iterated fractal domains~\cite{LV96}, spectral phenomena arising from arithmetic scaling relations in square sprays~\cite{Faw97}, and spectral asymptotics for domains with fractal boundaries~\cite{MV97}.
Lapidus, Pearse and Winter~\cite{LPW11} developed tube formulae for fractal sprays and self-similar tilings.
More recently, Kombrink and Schmidt~\cite{KS25} studied spectral remainders and parallel volumes for Koch-snowflake sprays.

Throughout, we write $\mathcal H^1$ for the one-dimensional Hausdorff measure and $\operatorname{per}(R)$ for the perimeter of a rectangle $R$.
For open rectangles $U$, we use $-\Delta_U^{\mathrm N}$ and $N_{\mathrm N}(\lambda;U)$ for the Neumann Laplacian and its counting function, defined by the same quadratic form on $H^1(U)$ and with the zero eigenvalue included in the count.

Section~\ref{sec:stability} proves the stability theorem and derives the spectral asymptotics of sprays.
Section~\ref{sec:jordan-domains} constructs the two domains and verifies their spectral asymptotics, Minkowski contents, and the Jordan property.

\section{Spectral stability and asymptotics for sprays}\label{sec:stability}
In this section, we establish spectral stability under rectangular connections and derive the spectral asymptotics of rectangular sprays.

\begin{figure}[!htbp]
\centering
\resizebox{275.20366pt}{!}{%
\begin{tikzpicture}[x=3.350cm,y=3.350cm,line join=miter,line cap=butt]
\tikzset{spray room/.style={fill=black!17,draw=black!63,line width=.20pt}}
\draw[spray room] (0,0) rectangle (1,1);
\foreach \xl/\xr in {1.036/1.187,1.214/1.365,1.392/1.543,1.57/1.721}{%
  \foreach \yb/\yt in {0/0.151,0.178/0.329,0.356/0.507,0.534/0.685}{%
    \draw[spray room] (\xl,\yb) rectangle (\xr,\yt);
  }%
}
\foreach \xl/\xr in {1.735/1.782,1.791/1.838,1.847/1.894,1.903/1.95,1.959/2.006,2.015/2.062,2.071/2.118,2.127/2.174,2.183/2.23}{%
  \foreach \yb/\yt in {0/0.047,0.056/0.103,0.112/0.159,0.168/0.215,0.224/0.271,0.28/0.327,0.336/0.383,0.392/0.439,0.448/0.495}{%
    \draw[spray room] (\xl,\yb) rectangle (\xr,\yt);
  }%
}
\foreach \xl/\xr in {2.236/2.256,2.26/2.28,2.284/2.304,2.308/2.328,2.332/2.352,2.356/2.376,2.38/2.4,2.404/2.424,2.428/2.448,2.452/2.472,2.476/2.496,2.5/2.52,2.524/2.544,2.548/2.568,2.572/2.592,2.596/2.616}{%
  \foreach \yb/\yt in {0/0.02,0.024/0.044,0.048/0.068,0.072/0.092,0.096/0.116,0.12/0.14,0.144/0.164,0.168/0.188,0.192/0.212,0.216/0.236,0.24/0.26,0.264/0.284,0.288/0.308,0.312/0.332,0.336/0.356,0.36/0.38}{%
    \draw[spray room] (\xl,\yb) rectangle (\xr,\yt);
  }%
}
\node[font=\large,anchor=west] at (2.686,0.02) {$\cdots$};
\end{tikzpicture}%
}
\caption{An example of a spray generated by a square.}
\label{fig:disconnected-spray}
\end{figure}
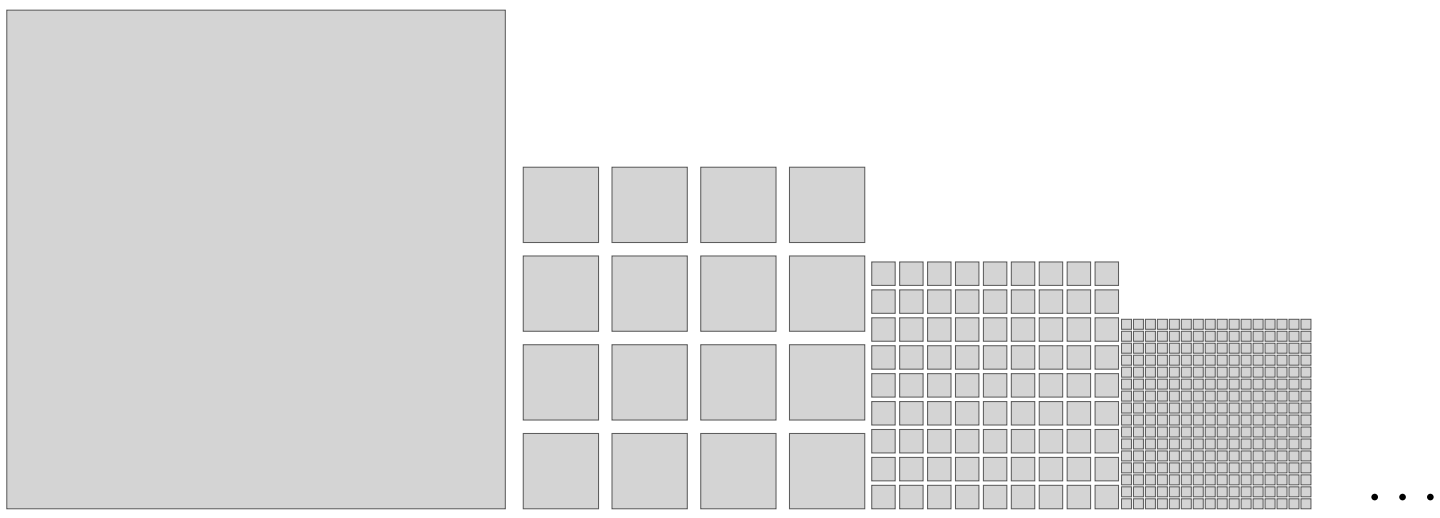

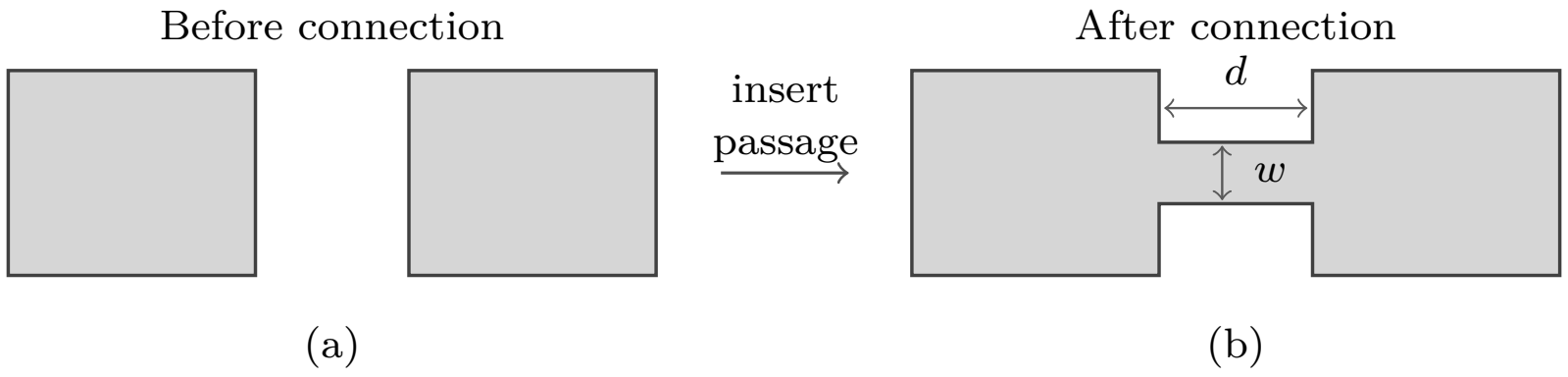
\begin{figure}[!htbp]
\centering
\resizebox{298.40665pt}{75.89287pt}{%
\begin{tikzpicture}[x=1.15cm,y=1.15cm,line join=miter,line cap=butt]

\fill[black!16] (0,0) rectangle (1.45,1.2);
\fill[black!16] (2.35,0) rectangle (3.8,1.2);
\draw[black!75,line width=.65pt] (0,0) rectangle (1.45,1.2);
\draw[black!75,line width=.65pt] (2.35,0) rectangle (3.8,1.2);
\node[font=\scriptsize] at (1.90,1.47) {Before connection};
\node[font=\scriptsize,anchor=north] at (1.90,-.18) {(a)};

\draw[->,black!70,line width=.6pt] (4.18,.60)--(4.93,.60);
\node[font=\scriptsize,align=center] at (4.56,.92) {insert\\passage};

\path[fill=black!16]
 (5.30,0)--(6.75,0)--(6.75,.42)--(7.65,.42)--(7.65,0)
 --(9.10,0)--(9.10,1.2)--(7.65,1.2)--(7.65,.78)
 --(6.75,.78)--(6.75,1.2)--(5.30,1.2)--cycle;
\fill[black!16] (6.75,.42) rectangle (7.65,.78);
\draw[black!75,line width=.65pt]
 (5.30,0)--(6.75,0)--(6.75,.42)--(7.65,.42)--(7.65,0)
 --(9.10,0)--(9.10,1.2)--(7.65,1.2)--(7.65,.78)
 --(6.75,.78)--(6.75,1.2)--(5.30,1.2)--cycle;

\draw[<->,black!65,line width=.45pt] (6.78,.98)--(7.62,.98);
\node[font=\scriptsize,anchor=south] at (7.20,1.00) {$d$};
\draw[<->,black!65,line width=.45pt] (7.12,.44)--(7.12,.76);
\node[font=\scriptsize,anchor=west] at (7.19,.60) {$w$};
\node[font=\scriptsize] at (7.20,1.47) {After connection};
\node[font=\scriptsize,anchor=north] at (7.20,-.18) {(b)};
\end{tikzpicture}%
}
\caption{Insertion of a rectangular passage between two rooms.}
\label{fig:connection-types}
\end{figure}

Theorem~\ref{thm:stability} shows that when thin rectangular passages are inserted between the rooms of a spray as in Figure~\ref{fig:disconnected-spray}, in the manner illustrated in Figure~\ref{fig:connection-types}, to obtain an open set as in Figure~\ref{fig:jordan-square}, the difference between the eigenvalue counting functions before and after the insertion is $o(\lambda^{D/2})$ after accounting for the total area of the passages.

\FloatBarrier

\begin{theorem}\label{thm:stability}
Let $D\in(1,2)$ and let $G=(0,a)\times(0,b)$ with $a,b>0$.
We assume the following conditions.
\begin{enumerate}
\item\label{cond:stability-rooms}
The rectangles $R_j=x_j+\ell_jG$, with $x_j\in\R^2$ and $\ell_j>0$, have pairwise disjoint closures, and $\bigcup_{j\ge1}R_j$ is bounded.
Moreover, we have
\[
 \ell_j=j^{-1/D}(1+o(1))
\]
as $j\to\infty$.

\item\label{cond:stability-passages}
Let $\mathcal A$ be a finite or countable index set, and let $(P_{\alpha})_{\alpha\in\mathcal A}$ be a family of open rectangles with sides parallel to the coordinate axes, each congruent to $(0,d_{\alpha})\times(0,w_{\alpha})$, where $d_{\alpha},w_{\alpha}>0$.
For each $\alpha\in\mathcal A$, let $S_{\alpha}^-$ and $S_{\alpha}^+$ be two opposite closed sides of $P_{\alpha}$ of length $w_{\alpha}$, each contained in the relative interior of a side of a different rectangle $R_j$.
We assume that
\[
 \overline{P_{\alpha}}\cap\bigcup_{j\ge1}\overline{R_j}
 =S_{\alpha}^-\cup S_{\alpha}^+
\]
for every $\alpha\in\mathcal A$, and that
\[
 \overline{P_{\alpha}}\cap\overline{P_{\beta}}=\varnothing
\]
for all distinct $\alpha,\beta\in\mathcal A$.

\item\label{cond:stability-windows}
We set
\[
 W\coloneqq \bigcup_{\alpha\in\mathcal A}
 \bigl(\operatorname{relint}S_{\alpha}^-
       \cup\operatorname{relint}S_{\alpha}^+\bigr),
\]
where $\operatorname{relint}$ denotes the relative interior, and
\[
 W_j\coloneqq W\cap\partial R_j,\qquad
 \widehat W_j\coloneqq \ell_j^{-1}(W_j-x_j)\subset\partial G.
\]
We assume that $\mathcal H^1(\widehat W_j)\to0$ as $j\to\infty$.

\item\label{cond:stability-summability}
The side lengths satisfy
\[
 \sum_{\alpha\in\mathcal A}(d_{\alpha}+w_{\alpha})<\infty.
\]
\end{enumerate}
We set
\[
 \mathcal R\coloneqq \bigcup_{j\ge1}R_j,\qquad
 \Omega\coloneqq \mathcal R\cup\bigcup_{\alpha\in\mathcal A}P_{\alpha}\cup W.
\]
Then $\Omega$ is a bounded open set and
\[
 N_{\D}(\lambda;\Omega)-N_{\D}(\lambda;\mathcal R)
 =\frac{|\Omega|-|\mathcal R|}{4\pi}\lambda
 +o(\lambda^{D/2})
\]
as $\lambda\to\infty$.
\end{theorem}

We call the rectangles $R_j$ \emph{rooms} and the rectangles $P_{\alpha}$ \emph{passages}, following the terminology used, for example, in~\cite{Fra79,HSS91,BEW13}.
We call the relative interiors of $S_{\alpha}^-$ and $S_{\alpha}^+$ \emph{windows}, following the terminology used, for example, in~\cite[Section~2.3]{BK22}.
Each passage connects two rooms through two windows, as illustrated in Figure~\ref{fig:connection-types}.

\FloatBarrier
For an open rectangle $G=(0,a)\times(0,b)$ with $a,b>0$ and an $\mathcal H^1$-measurable subset $\gamma\subset\partial G$, we define
\[
 \mathcal V(G,\gamma)\coloneqq \bigl\{u\in H^1(G):
 \operatorname{Tr}u=0\ \text{a.e. on }\partial G\setminus\gamma\bigr\}.
\]
Here $\operatorname{Tr}$ is the Sobolev trace and ``a.e.'' refers to $\mathcal H^1$.
The Dirichlet energy on $\mathcal V(G,\gamma)$ defines a densely defined closed form, whose associated operator has compact resolvent by the compact embedding $H^1(G)\hookrightarrow L^2(G)$.
Its eigenvalues, repeated according to multiplicity, are denoted by $0\le\mu_1^{\mathrm{mix}}(G;\gamma) \le\mu_2^{\mathrm{mix}}(G;\gamma)\le\cdots$.
We write
\[
 N_{\mathrm{mix}}(s;G,\gamma)
 \coloneqq \#\{k\ge1:\mu_k^{\mathrm{mix}}(G;\gamma)\le s\}
\]
for the associated eigenvalue counting function.
In the form sense, this corresponds to Dirichlet conditions on $\partial G\setminus\gamma$ and Neumann conditions on $\gamma$.
We write $\mathbf1_A$ for the indicator of a set $A$.

\begin{lemma}\label{lem:shrink}
Let $G=(0,a)\times(0,b)$ with $a,b>0$, and let $\gamma_j\subset\partial G$ be $\mathcal H^1$-measurable sets such that $\mathcal H^1(\gamma_j)\to0$ as $j\to\infty$.
For each fixed $k\ge1$, the $k$th mixed eigenvalue satisfies
\[
\mu_k^{\mathrm{mix}}(G;\gamma_j)\longrightarrow\lambda_k^{\D}(G)
\]
as $j\to\infty$.
\end{lemma}

\begin{proof}
We fix $k\ge1$.
To prove the asserted convergence, it suffices to show
\[
 \limsup_{j\to\infty}\mu_k^{\mathrm{mix}}(G;\gamma_j)
 \le\lambda_k^{\D}(G)
 \le\liminf_{j\to\infty}\mu_k^{\mathrm{mix}}(G;\gamma_j).
\]
By the min--max principle, we have
\[
 \lambda_k^{\D}(G)
 =\inf_{\substack{V\subset H_0^1(G)\\\dim V=k}}
 \sup_{u\in V\setminus\{0\}}
 \frac{\int_G\|\nabla u\|^2\,dx}{\int_G|u|^2\,dx}
\]
and
\[
 \mu_k^{\mathrm{mix}}(G;\gamma_j)
 =\inf_{\substack{V\subset\mathcal V(G,\gamma_j)\\\dim V=k}}
 \sup_{u\in V\setminus\{0\}}
 \frac{\int_G\|\nabla u\|^2\,dx}{\int_G|u|^2\,dx}.
\]
Since $H_0^1(G)\subset\mathcal V(G,\gamma_j)$, we immediately obtain $\mu_k^{\mathrm{mix}}(G;\gamma_j)\le\lambda_k^{\D}(G)$.
Thus the first inequality holds.

To prove the second inequality, we set
\[
 L_k\coloneqq \liminf_{j\to\infty}\mu_k^{\mathrm{mix}}(G;\gamma_j).
\]
By the min--max principle, it suffices to construct a $k$-dimensional subspace $V_k\subset H_0^1(G)$ such that
\[
 \int_G\|\nabla u\|^2\,dx
 \le L_k\|u\|_{L^2(G)}^2
 \qquad\text{for all }u\in V_k.
\]

We choose a subsequence $(j_m)_{m\ge1}$ such that
\[
 \mu_k^{\mathrm{mix}}(G;\gamma_{j_m})
 \longrightarrow L_k
\]
as $m\to\infty$.
For each $m\ge1$, we choose $L^2(G)$-orthonormal eigenfunctions $u_{j_m,1},\ldots,u_{j_m,k}$ corresponding to the first $k$ mixed eigenvalues $\mu_1^{\mathrm{mix}}(G;\gamma_{j_m}),\ldots, \mu_k^{\mathrm{mix}}(G;\gamma_{j_m})$.

For each $i=1,\ldots,k$, we have
\[
 \|u_{j_m,i}\|_{H^1(G)}^2
 =1+\mu_i^{\mathrm{mix}}(G;\gamma_{j_m})
 \le1+\lambda_k^{\D}(G).
\]
Thus the sequence $(u_{j_m,i})_{m\ge1}$ is bounded in $H^1(G)$ for each $i=1,\ldots,k$.
Since $k$ is fixed, by weak compactness in $H^1(G)$ and compactness of the embedding and trace map, we may pass to a common further subsequence, still denoted by $(j_m)_{m\ge1}$, such that
\[
 \begin{aligned}
 u_{j_m,i}&\longrightarrow u_i
 &&\text{weakly in }H^1(G),\\
 u_{j_m,i}&\longrightarrow u_i
 &&\text{strongly in }L^2(G),\\
 \operatorname{Tr}u_{j_m,i}
 &\longrightarrow\operatorname{Tr}u_i
 &&\text{strongly in }L^2(\partial G).
 \end{aligned}
\]
as $m\to\infty$ for each $i=1,\ldots,k$.

The limits $u_1,\ldots,u_k$ are orthonormal in $L^2(G)$.
Since $\operatorname{Tr}u_{j_m,i}=0$ a.e. on $\partial G\setminus\gamma_{j_m}$, we have
\[
 \|\operatorname{Tr}u_i\|_{L^2(\partial G)}
 \le
 \|\operatorname{Tr}(u_i-u_{j_m,i})\|_{L^2(\partial G)}
 +
 \|\mathbf1_{\gamma_{j_m}}\operatorname{Tr}u_i\|_{L^2(\partial G)}
 \to 0
\]
as $m\to\infty$, by strong trace convergence, $\mathcal H^1(\gamma_{j_m})\to0$, and absolute continuity of the integral.
Hence $u_i\in H_0^1(G)$ for each $i=1,\ldots,k$.
We set $V_k\coloneqq \operatorname{span}\{u_1,\ldots,u_k\}$.
Then $V_k\subset H_0^1(G)$ and $\dim V_k=k$.

For any $u=\sum_{i=1}^k c_i u_i\in V_k$, weak lower semicontinuity and orthogonality of the eigenfunctions in the energy form give
\[
 \int_G\|\nabla u\|^2\,dx
 \le\liminf_{m\to\infty}
 \sum_{i=1}^k|c_i|^2\mu_i^{\mathrm{mix}}(G;\gamma_{j_m})
 \le L_k\sum_{i=1}^k|c_i|^2
 =L_k\|u\|_{L^2(G)}^2.
\]
Thus $V_k$ has the required properties, and the min--max principle gives $\lambda_k^{\D}(G)\le L_k$.
This proves the convergence.
\end{proof}

\begin{lemma}\label{lem:roomstab}
Let $D\in(1,2)$ and let $G=(0,a)\times(0,b)$ with $a,b>0$.
Let $(\ell_j)_{j\ge1}$ be positive and satisfy
\[
 \ell_j=j^{-1/D}(1+o(1))
\]
as $j\to\infty$.
If the $\mathcal H^1$-measurable sets $\gamma_j\subset\partial G$ satisfy $\mathcal H^1(\gamma_j)\to0$ as $j\to\infty$, then
\[
\sum_{j\ge1}\left(
N_{\mathrm{mix}}(\lambda\ell_j^2;G,\gamma_j)
-N_{\D}(\lambda\ell_j^2;G)\right)
=o(\lambda^{D/2})
\]
as $\lambda\to\infty$.
The sum has only finitely many non-zero summands for each fixed $\lambda$.
\end{lemma}
\begin{proof}
We use the dominated convergence theorem.
For $\lambda>0$ and $t>0$, we set $j_\lambda(t)\coloneqq \lceil\lambda^{D/2}t\rceil$ and $s_\lambda(t)\coloneqq \lambda\ell_{j_\lambda(t)}^2$.
By the assumption on the scaling sequence, we have
\[
 s_\lambda(t)\longrightarrow t^{-2/D},\qquad
 s_\lambda(t)\le C_0^2t^{-2/D},
\]
where the convergence is as $\lambda\to\infty$ for each fixed $t>0$ and the bound follows from $\ell_j\le C_0j^{-1/D}$ for a constant $C_0$ independent of $\lambda$ and $t$.

We set
\[
 F_\lambda(t)
 \coloneqq N_{\mathrm{mix}}(s_\lambda(t);G,\gamma_{j_\lambda(t)})
 -N_{\D}(s_\lambda(t);G).
\]
Then we have
\[
 \int_0^\infty F_\lambda(t)\,dt
 =\lambda^{-D/2}\sum_{j\ge1}\left(
 N_{\mathrm{mix}}(\lambda\ell_j^2;G,\gamma_j)
 -N_{\D}(\lambda\ell_j^2;G)\right).
\]
To apply the dominated convergence theorem, it suffices to show that $F_\lambda(t)\to0$ for almost every $t>0$ as $\lambda\to\infty$ and that $F_\lambda$ admits an integrable majorant independent of $\lambda$ for all sufficiently large $\lambda$.

We first show the almost everywhere convergence.
By Lemma~\ref{lem:shrink}, $F_\lambda(t)\to0$ for every $t>0$ for which $t^{-2/D}$ is not a Dirichlet eigenvalue of $G$. Indeed, only finitely many eigenvalue indices need be considered, by comparison with the Neumann eigenvalues on a bounded energy interval.
Since the exceptional set is countable, the convergence holds for almost every $t>0$.

We next construct an integrable majorant.
The Neumann eigenvalues of $G$ are known to be $\pi^2(m^2/a^2+k^2/b^2)$ with $m,k\in\{0,1,2,\ldots\}$, whereas the Dirichlet eigenvalues are given by the same expression with $m,k\ge1$.
Counting the pairs $(m,k)$ for which at least one index is zero, we obtain
\begin{equation}\label{eq:reference-bound}
 0\le N_{\mathrm N}(s;G)-N_{\D}(s;G)
 =1+\left\lfloor\frac{a\sqrt{s}}{\pi}\right\rfloor
 +\left\lfloor\frac{b\sqrt{s}}{\pi}\right\rfloor
 \le C(1+\sqrt{s})
\end{equation}
for every $s\ge0$, where $C$ depends only on $G$.

Moreover, by Lemma~\ref{lem:shrink}, we have $\mu_1^{\mathrm{mix}}(G;\gamma_j)\to\lambda_1^{\D}(G)>0$ as $j\to\infty$.
We choose $R>0$ such that $C_0^2R^{-2/D}<\lambda_1^{\D}(G)/2$.
Then $F_\lambda(t)=0$ for every $t\ge R$ and all sufficiently large $\lambda$.
By the min--max principle and estimate~\eqref{eq:reference-bound}, we have
\[
 0\le F_\lambda(t)
 \le C_1(1+t^{-1/D})\mathbf1_{(0,R)}(t)
\]
for all sufficiently large $\lambda$, where $C_1$ is independent of $\lambda$ and $t$.
The right-hand side is integrable since $D>1$.

For each fixed $\lambda$, the sum has only finitely many non-zero summands, since $\ell_j\to0$ and $\mu_1^{\mathrm{mix}}(G;\gamma_j)\to\lambda_1^{\D}(G)>0$ as $j\to\infty$.

The dominated convergence theorem therefore gives
\[
 \lim_{\lambda\to\infty}
 \lambda^{-D/2}\sum_{j\ge1}\left(
 N_{\mathrm{mix}}(\lambda\ell_j^2;G,\gamma_j)
 -N_{\D}(\lambda\ell_j^2;G)\right)
 =0.
\]
This proves the lemma.
\end{proof}

\begin{lemma}\label{lem:passages}
Let $\mathcal A$ be a finite or countable index set, and let $(P_{\alpha})_{\alpha\in\mathcal A}$ be a family of open rectangles with sides parallel to the coordinate axes, each congruent to $(0,d_{\alpha})\times(0,w_{\alpha})$, where $d_{\alpha},w_{\alpha}>0$.
We assume that
\[
 \sum_{\alpha\in\mathcal A}(d_{\alpha}+w_{\alpha})<\infty.
\]
For each $\alpha\in\mathcal A$, let $S_{\alpha}^-$ and $S_{\alpha}^+$ be two opposite closed sides of $P_{\alpha}$ of length $w_{\alpha}$.
We denote by $N_{\mathrm{mix}}(\lambda;P_{\alpha})$ the eigenvalue counting function of the Laplacian with Neumann conditions on $S_{\alpha}^-\cup S_{\alpha}^+$ and Dirichlet conditions on $\partial P_{\alpha}\setminus(S_{\alpha}^-\cup S_{\alpha}^+)$, in the form sense.
Then, for each $B\in\{\D,\mathrm{mix}\}$, we have
\[
 \sum_{\alpha\in\mathcal A}N_B(\lambda;P_{\alpha})
 =\frac{\lambda}{4\pi}\sum_{\alpha\in\mathcal A}|P_{\alpha}|
 +O(\sqrt\lambda)
\]
as $\lambda\to\infty$.
\end{lemma}

\begin{proof}
We first establish an estimate for a single rectangle $P=(0,d)\times(0,w)$ with $d,w>0$.
For the mixed boundary conditions, we impose Neumann conditions on $\{0,d\}\times[0,w]$ and Dirichlet conditions on the remaining boundary.

The Dirichlet eigenvalues of $P$ are $\pi^2(m^2/d^2+k^2/w^2)$ with $m,k\ge1$, whereas the mixed eigenvalues are given by the same expression with $m\ge0$ and $k\ge1$.

For $\lambda>0$, we set $X\coloneqq d\sqrt\lambda/\pi$ and $Y\coloneqq w\sqrt\lambda/\pi$.
Then we have
\[
 N_{\D}(\lambda;P)
 =\#\left\{(m,k)\in\mathbb N^2:
 \frac{m^2}{X^2}+\frac{k^2}{Y^2}\le1\right\},
\]
where $\mathbb N\coloneqq \{1,2,\ldots\}$.
We set $f(x)\coloneqq Y\sqrt{1-(x/X)^2}$ for $0\le x\le X$ and $f(x)\coloneqq 0$ for $x>X$.
Then we have
\[
 N_{\D}(\lambda;P)=\sum_{m\ge1}\lfloor f(m)\rfloor.
\]
Since $f$ is non-increasing, we have
\[
 0\le\int_0^\infty f(x)\,dx-\sum_{m\ge1}f(m)
 \le f(0)=Y.
\]
Rounding down at most $\lfloor X\rfloor$ terms adds an error of at most $X$.
Since the integral equals $\pi XY/4$, we obtain
\[
 0\le\frac{dw}{4\pi}\lambda-N_{\D}(\lambda;P)
 \le X+Y=\frac{d+w}{\pi}\sqrt\lambda.
\]

Counting the additional pairs $(m,k)$ with $m=0$ gives
\[
 N_{\mathrm{mix}}(\lambda;P)-N_{\D}(\lambda;P)
 =\left\lfloor\frac{w\sqrt\lambda}{\pi}\right\rfloor
 \le\frac{w}{\pi}\sqrt\lambda.
\]
Combining these estimates, we obtain
\[
 \left|N_B(\lambda;P)-\frac{|P|}{4\pi}\lambda\right|
 \le\frac{d+w}{\pi}\sqrt\lambda
\]
for each $B\in\{\D,\mathrm{mix}\}$.

Since each $P_{\alpha}$ is congruent to $(0,d_{\alpha})\times(0,w_{\alpha})$, the same estimate holds for each $\alpha\in\mathcal A$.
Summing over $\alpha\in\mathcal A$, we obtain
\[
 \sum_{\alpha\in\mathcal A}
 \left|N_B(\lambda;P_{\alpha})-\frac{|P_{\alpha}|}{4\pi}\lambda\right|
 \le\frac{\sqrt\lambda}{\pi}
 \sum_{\alpha\in\mathcal A}(d_{\alpha}+w_{\alpha}).
\]
By the assumption $\sum_{\alpha\in\mathcal A}(d_{\alpha}+w_{\alpha})<\infty$, the right-hand side is $O(\sqrt\lambda)$.
The asserted asymptotic formula follows.
\end{proof}

\begin{proof}[Proof of Theorem~\ref{thm:stability}]
By conditions~(\ref{cond:stability-rooms}) and (\ref{cond:stability-passages}), all rectangles lie in a common bounded region.
At each point of $W$, the two incident rectangles contain opposite half-neighbourhoods.
Hence $\Omega$ is bounded and open.

By Lemmas~\ref{lem:roomstab} and~\ref{lem:passages}, it suffices to establish the following bracketing inequalities.
\[
 N_{\D}(\lambda;\mathcal R)
 +\sum_{\alpha\in\mathcal A}N_{\D}(\lambda;P_{\alpha})
 \le N_{\D}(\lambda;\Omega)
 \le\sum_{j\ge1}N_{\mathrm{mix}}(\lambda\ell_j^2;G,\widehat W_j)
 +\sum_{\alpha\in\mathcal A}N_{\mathrm{mix}}(\lambda;P_{\alpha}).
\]

By conditions~(\ref{cond:stability-rooms}) and (\ref{cond:stability-passages}), the rectangle interiors are pairwise disjoint.
Since $|W|=0$, restriction identifies $L^2(\Omega)$ with
\[
 \bigoplus_{j\ge1}L^2(R_j)
 \oplus\bigoplus_{\alpha\in\mathcal A}L^2(P_{\alpha}).
\]
In particular, we have $|\Omega|-|\mathcal R|=\sum_{\alpha\in\mathcal A}|P_{\alpha}|$.

We define
\[
 \mathcal V_j(R_j)
 \coloneqq \{u\in H^1(R_j):
 \operatorname{Tr}u=0\ \text{a.e. on }\partial R_j\setminus W_j\}
\]
and
\[
 \mathcal V_{\alpha}(P_{\alpha})
 \coloneqq \{u\in H^1(P_{\alpha}):
 \operatorname{Tr}u=0\ \text{a.e. on }
 \partial P_{\alpha}\setminus(S_{\alpha}^-\cup S_{\alpha}^+)\}.
\]
Zero extension of functions in $H_0^1(R_j)$ and $H_0^1(P_{\alpha})$ gives the first inclusion in
\[
 \bigoplus_{j\ge1}H_0^1(R_j)
 \oplus\bigoplus_{\alpha\in\mathcal A}H_0^1(P_{\alpha})
 \ \subset\ H_0^1(\Omega)\ \subset\
 \bigoplus_{j\ge1}\mathcal V_j(R_j)
 \oplus\bigoplus_{\alpha\in\mathcal A}\mathcal V_{\alpha}(P_{\alpha}).
\]
The second inclusion follows by restricting functions in $C_c^\infty(\Omega)$ to the rectangles and using density, since, by conditions~(\ref{cond:stability-rooms}) and (\ref{cond:stability-passages}), all rectangle boundary points outside $W$ lie outside $\Omega$.
The direct sums are taken with respect to the form norms, and the quadratic forms agree on common elements.

By condition~(\ref{cond:stability-windows}) and Lemma~\ref{lem:shrink}, we have
\[
 \mu_1^{\mathrm{mix}}(G;\widehat W_j)
 \longrightarrow\lambda_1^{\D}(G)>0
\]
as $j\to\infty$.
Since $\ell_j\to0$ as $j\to\infty$ by condition~(\ref{cond:stability-rooms}), the first mixed eigenvalue of $R_j$ satisfies
\[
 \ell_j^{-2}\mu_1^{\mathrm{mix}}(G;\widehat W_j)
 \longrightarrow\infty
\]
as $j\to\infty$.
Similarly, by condition~(\ref{cond:stability-summability}), the first mixed eigenvalue $\pi^2/w_{\alpha}^2$ of $P_{\alpha}$ tends to infinity along any infinite sequence of distinct indices in $\mathcal A$.
Since the first Dirichlet eigenvalues are no smaller than the corresponding first mixed eigenvalues and each component operator has compact resolvent, both bracketing operators have compact resolvent.

The min--max principle therefore yields the desired bracketing inequalities.
\end{proof}
We next derive the spectral asymptotics of rectangular sprays.
We use the spectral zeta function $\zeta_G$ introduced in Section~\ref{sec:intro}.
In particular, $\zeta_G(D/2)$ below denotes the value of its meromorphic continuation, since $D/2\in(1/2,1)$ lies outside the convergence region of the defining series.

The following result is based on the spray calculation in~\cite[Theorem~3.2 and Remark~3.3]{LP96}.
We give a proof under our assumption on the scaling sequence.
\begin{lemma}
\label{lem:spray}
Let $G=(0,a)\times(0,b)$ be a rectangle with $a,b>0$, let $D\in(1,2)$, and let $(\ell_j)_{j\ge1}$ be a positive sequence satisfying $\ell_j=j^{-1/D}(1+o(1))$ as $j\to\infty$.
Let $\mathcal R$ be a bounded spray with generator $G$ and scaling sequence $(\ell_j)_{j\ge1}$.
Then we have
\[
 N_{\D}(\lambda;\mathcal R)
 =\frac{|G|}{4\pi}\lambda\sum_{j\ge1}\ell_j^2
 +\zeta_G(D/2)\lambda^{D/2}
 +o(\lambda^{D/2})
\]
as $\lambda\to\infty$.
\end{lemma}

\begin{proof}
We set $c\coloneqq |G|/(4\pi)$ and $f(u)\coloneqq N_{\D}(u;G)-cu$ for $u\ge0$.
Since $\sum_{j\ge1}\ell_j^2<\infty$, the spectral direct sum gives
\[
 N_{\D}(\lambda;\mathcal R)-c\lambda\sum_{j\ge1}\ell_j^2
 =\sum_{j\ge1}f(\lambda\ell_j^2).
\]
Thus it suffices to show that
\[
 \lim_{\lambda\to\infty}\lambda^{-D/2}
 \sum_{j\ge1}f(\lambda\ell_j^2)=\zeta_G(D/2).
\]

To this end, we use the dominated convergence theorem.
As in the proof of Lemma~\ref{lem:roomstab}, for $\lambda>0$ and $t>0$, we set $s_\lambda(t)\coloneqq \lambda\ell_{\lceil\lambda^{D/2}t\rceil}^2$.
Then we have
\[
 \lambda^{-D/2}\sum_{j\ge1}f(\lambda\ell_j^2)
 =\int_0^\infty f(s_\lambda(t))\,dt.
\]
To apply the dominated convergence theorem, it suffices to show that $f(s_\lambda(t))\to f(t^{-2/D})$ for almost every $t>0$ as $\lambda\to\infty$ and that $f(s_\lambda(t))$ admits an integrable majorant independent of $\lambda$.

We first show the almost everywhere convergence.
By the assumption on the scaling sequence, we have $s_\lambda(t)\to t^{-2/D}$ as $\lambda\to\infty$ for each $t>0$.
Since $f$ is continuous except at the Dirichlet eigenvalues of $G$, we have
\[
 f(s_\lambda(t))\longrightarrow f(t^{-2/D})
\]
as $\lambda\to\infty$ for every $t>0$ for which $t^{-2/D}$ is not a Dirichlet eigenvalue of $G$.
Since the exceptional set is countable, the convergence holds for almost every $t>0$.

We next construct an integrable majorant.
By the estimate for a single rectangle in the proof of Lemma~\ref{lem:passages}, we have $|f(u)|\le C\sqrt u$ for all $u\ge0$.
Moreover, $f(u)=-cu$ for $0\le u<\lambda_1^{\D}(G)$.
As in the proof of Lemma~\ref{lem:roomstab}, we have $s_\lambda(t)\le C_0^2t^{-2/D}$.
We choose $R>0$ such that $C_0^2R^{-2/D}<\lambda_1^{\D}(G)$.
Then we have
\[
 |f(s_\lambda(t))|
 \le
 \begin{cases}
 CC_0t^{-1/D}, & 0<t<R,\\
 cC_0^2t^{-2/D}, & t\ge R.
 \end{cases}
\]
The right-hand side is integrable since $1<D<2$.

The dominated convergence theorem therefore gives
\[
 \lim_{\lambda\to\infty}\lambda^{-D/2}
 \sum_{j\ge1}f(\lambda\ell_j^2)
 =\int_0^\infty f(t^{-2/D})\,dt.
\]

It remains to show that the right-hand side equals $\zeta_G(D/2)$.
For $\operatorname{Re}z>1$, we have
\[
 \zeta_G(z)=z\int_0^\infty N_{\D}(u;G)u^{-z-1}\,du.
\]
Subtracting $cu$ on $[1,\infty)$ gives its meromorphic continuation to $\operatorname{Re}z>1/2$ in the form
\[
 \zeta_G(z)=z\int_0^1N_{\D}(u;G)u^{-z-1}\,du
 +z\int_1^\infty f(u)u^{-z-1}\,du+\frac{cz}{z-1}.
\]
Both integrals converge locally uniformly for $\operatorname{Re}z>1/2$.
Since $1/2<D/2<1$, we can combine the terms to obtain
\[
 \zeta_G(D/2)=\frac D2\int_0^\infty
 f(u)u^{-D/2-1}\,du
 =\int_0^\infty f(t^{-2/D})\,dt,
\]
where the last equality follows from the substitution $u=t^{-2/D}$.
This proves the lemma.
\end{proof}

\section{Proof of the main theorem}\label{sec:jordan-domains}

\subsection{Construction of the domains}\label{sec:geometry}
For the remainder of this section, we fix $D\in(1,2)$.
We set
\[
 q\coloneqq \left\lfloor\frac{D-1}{2-D}\right\rfloor+1.
\]
For each positive integer $n$, we set
\[
 M_n\coloneqq n^q,\qquad m_n\coloneqq M_n^2,\qquad
 J_n\coloneqq \sum_{k=1}^n m_k,\qquad r_n\coloneqq J_n^{-1/D},
\]
with $J_0\coloneqq0$, and
\[
 d_n^{\mathrm{in}}\coloneqq r_ne^{-n^2},\qquad
 d_n^{\mathrm{out}}\coloneqq r_{n+1}e^{-n^2}.
\]

Let $G=(0,a)\times(0,b)$ be a rectangular generator with $a,b\ge1/2$.
For each $n\ge1$, we arrange $m_n$ translated copies of $r_nG$ in an axis-parallel grid of $M_n$ rows and $M_n$ columns, leaving horizontal and vertical gaps of width $d_n^{\mathrm{in}}$ between adjacent rooms.
We call this arrangement the $n$th block and denote its smallest enclosing closed axis-parallel rectangle by $H_n$.
Its width and height are given by
\[
 \begin{aligned}
 A_n&\coloneqq M_na r_n+(M_n-1)d_n^{\mathrm{in}},\\
 B_n&\coloneqq M_nb r_n+(M_n-1)d_n^{\mathrm{in}}.
 \end{aligned}
\]
We arrange the blocks from left to right with their bottom sides on the horizontal axis, placing the lower-left corner of the first block at the origin and leaving a gap of width $d_n^{\mathrm{out}}$ between blocks $n$ and $n+1$.
The notation $H_n,A_n,B_n$ suppresses the dependence on the generator $G$.

Within block $n$, we connect horizontally adjacent rooms in every row and vertically adjacent rooms only in the leftmost column by square passages of side length $d_n^{\mathrm{in}}$, centred on the facing room sides.
There are $M_n(M_n-1)+(M_n-1)=m_n-1$ intrablock passages.
We connect the bottom-right room of block $n$ to the bottom-left room of block $n+1$ by a square passage of side length $d_n^{\mathrm{out}}$, centred on the left side of the latter room.

We enumerate the rooms as $(R_j)_{j\ge1}$ by increasing block index.
For $J_{n-1}<j\le J_n$, we set $\ell_j\coloneqq r_n$, so that $R_j$ is a translate of $\ell_jG$.
We denote by $\mathscr P_G$ the family of all passages and by $W_G$ the union of all windows, that is, the relative interiors of the two end sides of each passage.
We set
\[
 \mathcal R_G\coloneqq\bigcup_{j\ge1}R_j,\qquad
 \Omega_G\coloneqq \mathcal R_G\cup
 \bigcup_{P\in\mathscr P_G}P\cup W_G.
\]
The set $\mathcal R_G$ is the disconnected room spray.
The set $\Omega_G$ is open, since at each point of a window the two incident rectangles contain opposite half-neighbourhoods.

Distinct room closures are disjoint by the positive gaps between rooms and between blocks.
Within each block, horizontal passages lie in the column gaps strictly inside their respective rows, whereas vertical passages lie in the row gaps strictly inside the leftmost column.
Hence the intrablock passage closures are pairwise disjoint, and each meets only the closures of its two incident rooms, along the prescribed end sides.
The interblock passage closures lie in distinct gaps between consecutive blocks and meet neither intrablock passages nor nonincident rooms.
Since $a,b\ge1/2$ and $r_{n+1}<r_n$, we have
\[
 d_n^{\mathrm{in}}<\min(a,b)r_n,\qquad
 d_n^{\mathrm{out}}<br_{n+1}\le br_n.
\]
Thus all passage end sides lie in the relative interiors of the incident room sides.

The following lemma follows from the construction above and elementary calculations.

\begin{lemma}\label{lem:geometry}
The following properties hold.
\begin{enumerate}
\item\label{prop:geometry-summability}
We have
\[
 \sum_{n\ge1}(A_n+B_n+d_n^{\mathrm{out}})<\infty,
\]
and
\[
 \sum_{P\in\mathscr P_G}\per(P)
 =2\HH(W_G)<\infty.
\]

\item\label{prop:geometry-accumulation}
The open set $\Omega_G$ is bounded.
We set
\[
 p_G\coloneqq\left(\sum_{n\ge1}(A_n+d_n^{\mathrm{out}}),0\right).
\]
For every sequence $(z_n)_{n\ge1}$ with $z_n\in H_n$ for each $n\ge1$, we have $z_n\to p_G$ as $n\to\infty$.

\item\label{prop:geometry-scales}
The sequence $(\ell_j)_{j\ge1}$ is non-increasing and satisfies
\[
 \ell_j=j^{-1/D}(1+o(1))
\]
as $j\to\infty$.

\item\label{prop:geometry-windows}
We set $W_j\coloneqq W_G\cap\partial R_j$.
Then we have
\[
 \sup_{J_{n-1}<j\le J_n}\frac{\HH(W_j)}{r_n}
 \longrightarrow0
\]
as $n\to\infty$.

\item\label{prop:geometry-boundary}
We have
\begin{equation}\label{eq:boundary-inclusion}
 \partial\Omega_G\subseteq\{p_G\}\cup
 \bigcup_{j\ge1}\partial R_j\cup
 \bigcup_{P\in\mathscr P_G}\partial P.
\end{equation}
\end{enumerate}
\end{lemma}

\begin{figure}[htbp]
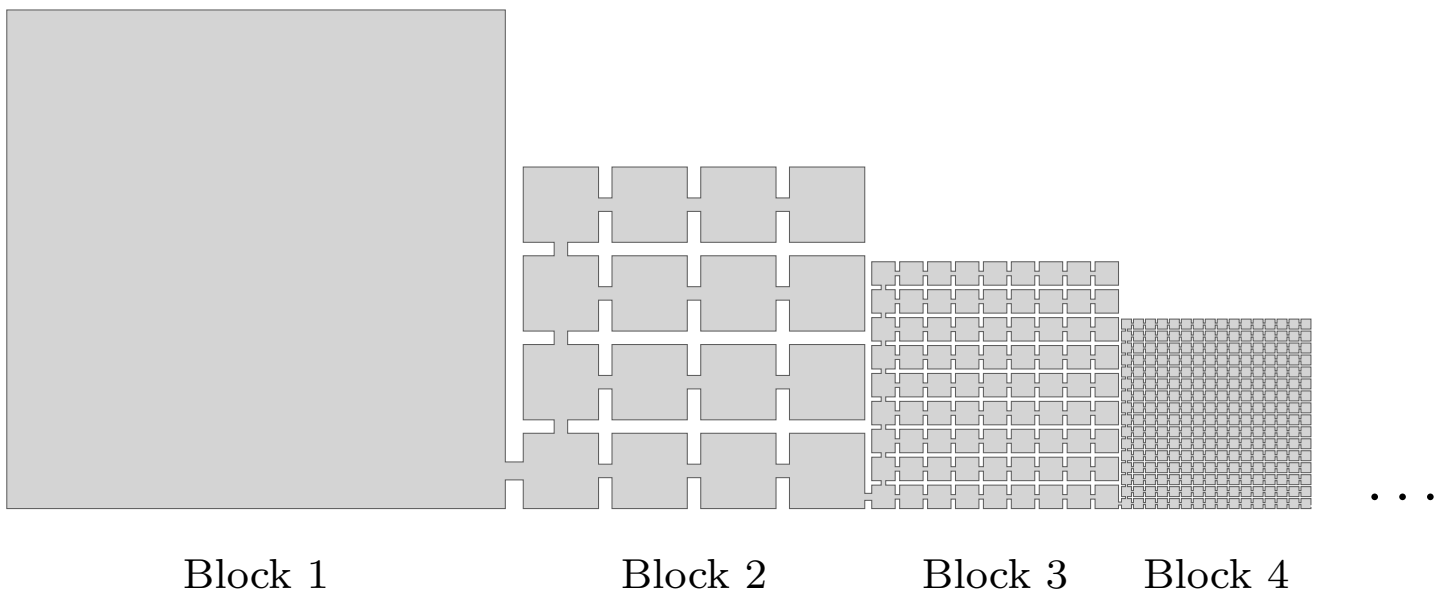

\centering
\resizebox{275.20366pt}{!}{%
%
}
\caption{Schematic illustration of $\Omega_1$ for $D=3/2$.
The gaps and passage widths are adjusted for clarity.}
\label{fig:jordan-square}
\end{figure}

\begin{figure}[htbp]
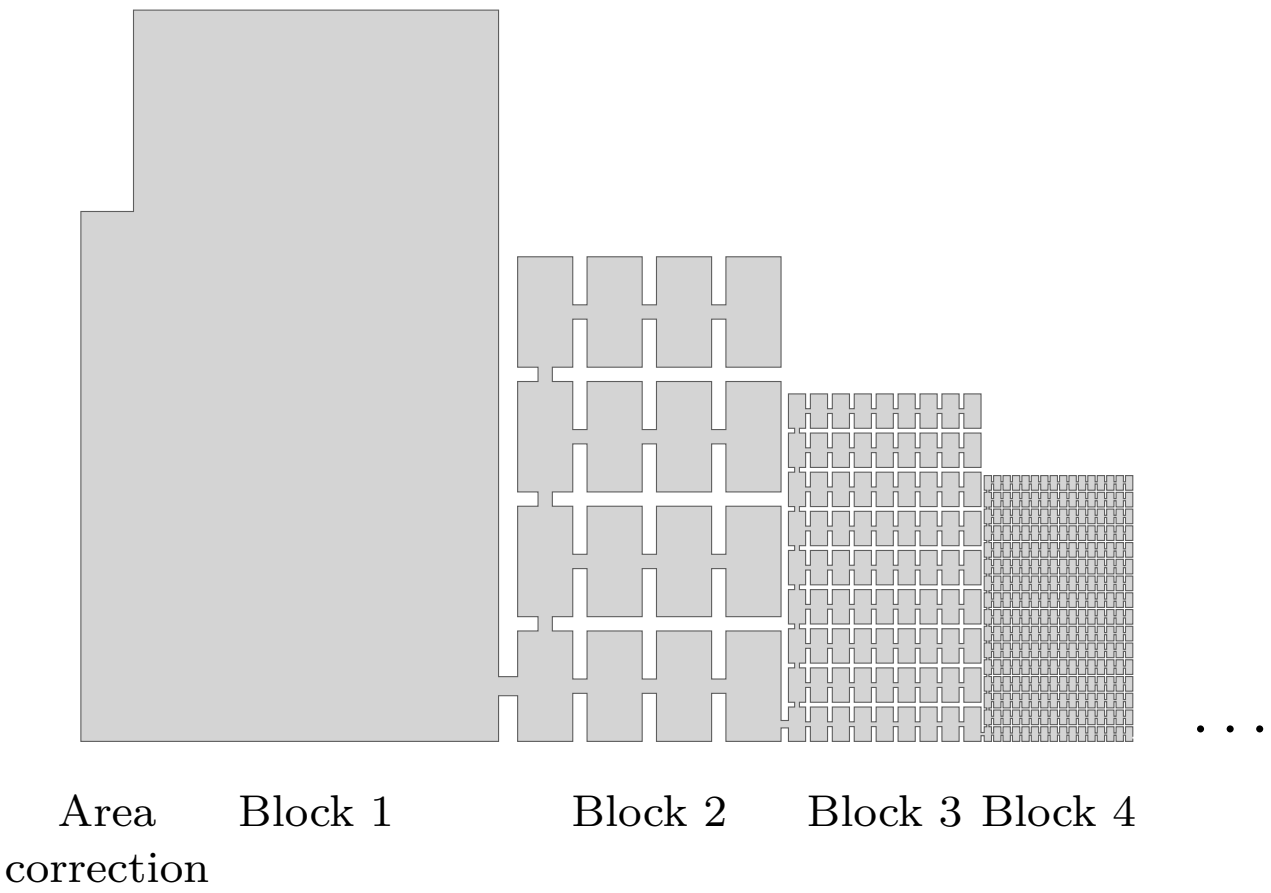

\centering
\resizebox{247.65688pt}{!}{%
%
%
}
\caption{Schematic illustration of $\Omega_2$ for $D=3/2$.
The gaps and passage widths are adjusted for clarity.
The small rectangle on the left is the area correction defined in Section~\ref{sec:geometry}.}
\label{fig:jordan-rectangle}
\end{figure}

We now choose the generators for the counterexamples.
Following~\cite[Example~4.1]{LP96} and~\cite[Section~2]{PP19}, we set
\[
 a_D\coloneqq\left(\frac{2}{D+2}\right)^{1/D}
\]
and choose the generators
\[
 G_1\coloneqq(0,1)^2,\qquad
 G_2\coloneqq(0,a_D)\times(0,2a_D).
\]
Since $a_D>1/2$, the above construction applies to both generators.
The scaling factors, passage dimensions and passage multiplicities are independent of $G$.
Hence $\Omega_{G_1}$ and $\Omega_{G_2}$ have the same total passage area.
By Lemma~\ref{lem:geometry} and $D<2$, we have
\[
 0<S\coloneqq \sum_{n\ge1}m_nr_n^2=\sum_{j\ge1}\ell_j^2<\infty.
\]
The total room areas are $S$ and $2a_D^2 S$, respectively, and $A_{\mathrm{add}}\coloneqq (1-2a_D^2)S>0$ for $1<D<2$.
To equalize the areas, we attach the rectangle
\[
 R_{\mathrm{add}}\coloneqq (-A_{\mathrm{add}},0)\times(0,1)
\]
to the left of the first room of $\Omega_{G_2}$, including the relative interior of the common side segment in the enlarged open set.
We set
\[
 \Omega_1\coloneqq \Omega_{G_1},\qquad
 \Omega_2\coloneqq \Omega_{G_2}\cup R_{\mathrm{add}}\cup I_{\mathrm{add}},
\]
where $I_{\mathrm{add}}\coloneqq \{0\}\times(0,1)$ is the relative interior of the common side segment.
The two rectangles sharing this segment contain opposite half-neighbourhoods at each of its points, so $\Omega_2$ is open.
Both sets are bounded, since $\Omega_{G_1}$ and $\Omega_{G_2}$ are bounded by Lemma~\ref{lem:geometry} and $R_{\mathrm{add}}$ is a bounded rectangle.
By the definition of $A_{\mathrm{add}}$ and the equality of passage areas, $|\Omega_1|=|\Omega_2|$.
This establishes property~(\ref{prop:main-area}) of Theorem~\ref{thm:main}.
\begin{example}
Let $D=3/2$.
Then we have $q=2$, $M_n=n^2$, $m_n=n^4$, and
\[
 J_n=\sum_{k=1}^n k^4,\qquad r_n=J_n^{-2/3}.
\]
The corresponding numerical values for the first four blocks are given in Table~\ref{tab:block-parameters}.

\begin{table}[htbp]
\centering
\caption{Block parameters for $D=3/2$.}
\label{tab:block-parameters}
\begin{tabular}{rrrrccc}
\toprule
$n$ & $M_n$ & $m_n$ & $J_n$ & $r_n$
    & $d_n^{\mathrm{in}}$ & $d_n^{\mathrm{out}}$\\
\midrule
1 & 1  & 1   & 1   & $1$
  & -- & $5.56\times10^{-2}$\\
2 & 4  & 16  & 17  & $1.51\times10^{-1}$
  & $2.77\times10^{-3}$ & $8.62\times10^{-4}$\\
3 & 9  & 81  & 98  & $4.70\times10^{-2}$
  & $5.81\times10^{-6}$ & $2.47\times10^{-6}$\\
4 & 16 & 256 & 354 & $2.00\times10^{-2}$
  & $2.25\times10^{-9}$ & $1.14\times10^{-9}$\\
\bottomrule
\end{tabular}
\end{table}

Figures~\ref{fig:disconnected-spray}, \ref{fig:jordan-square} and~\ref{fig:jordan-rectangle} illustrate the construction using the parameter values in Table~\ref{tab:block-parameters}.
Here $n$ is the block index, $M_n$ is the number of rows and columns in block $n$, $m_n$ is the number of rooms in block $n$, $J_n$ is the total number of rooms in the first $n$ blocks, and $r_n$ is the scaling factor of the rooms in block $n$.
The quantities $d_n^{\mathrm{in}}$ and $d_n^{\mathrm{out}}$ are the side lengths of the passages within block $n$ and of the passage between blocks $n$ and $n+1$, respectively.
The first block has no intrablock passages.

For clarity, the passage side lengths and the corresponding gaps are adjusted in the figures, while the room sizes and room counts are preserved.
The values of $d_2^{\mathrm{in}}$, $d_3^{\mathrm{in}}$ and $d_4^{\mathrm{in}}$ are replaced by $0.027$, $0.009$ and $0.004$, respectively, and those of $d_1^{\mathrm{out}}$, $d_2^{\mathrm{out}}$ and $d_3^{\mathrm{out}}$ by $0.036$, $0.014$ and $0.006$, respectively.
The window leading to the fifth block is drawn with length $0.0035$.

For the rectangular generator $G_2=(0,a_D)\times(0,2a_D)$, we have
\[
 a_D=\left(\frac{4}{7}\right)^{2/3}
 \approx0.689,\qquad 2a_D\approx1.38.
\]
The area correction rectangle has width $A_{\mathrm{add}}\approx0.0993$ and height $1$.
\end{example}

\FloatBarrier

\FloatBarrier
\subsection{Derivation of spectral asymptotics}\label{sec:application}
We verify property~(\ref{prop:main-spectrum}) of Theorem~\ref{thm:main}.
We first consider $G=(0,a)\times(0,b)$ with $a,b\ge1/2$ and the corresponding open set $\Omega_G$ constructed in Section~\ref{sec:geometry}.
Note that, by construction and Lemma~\ref{lem:geometry}, all hypotheses of Theorem~\ref{thm:stability} are satisfied.

\begin{proposition}\label{prop:spectrum}
For the open set $\Omega_G$ constructed in Section~\ref{sec:geometry}, we have
\[
 N_{\D}(\lambda;\Omega_G)
 =\frac{|\Omega_G|}{4\pi}\lambda
 +\zeta_G(D/2)\lambda^{D/2}
 +o(\lambda^{D/2})
\]
as $\lambda\to\infty$.
For $i=1,2$, we also have
\[
 N_{\D}(\lambda;\Omega_i)
 =\frac{|\Omega_i|}{4\pi}\lambda
 +\zeta_{G_i}(D/2)\lambda^{D/2}
 +o(\lambda^{D/2})
\]
as $\lambda\to\infty$.
\end{proposition}

\begin{proof}
The first formula follows from Theorem~\ref{thm:stability} and Lemma~\ref{lem:spray}, since $|\mathcal R_G|=|G|\sum_{j\ge1}\ell_j^2$.

Since $\Omega_1=\Omega_{G_1}$ and $|\Omega_2|=|\Omega_{G_2}|+A_{\mathrm{add}}$, it remains to show that
\[
 N_{\D}(\lambda;\Omega_2)-N_{\D}(\lambda;\Omega_{G_2})
 =\frac{A_{\mathrm{add}}}{4\pi}\lambda
 +o(\lambda^{D/2})
\]
as $\lambda\to\infty$.
To this end, we apply the bracketing argument in the proof of Theorem~\ref{thm:stability} with an additional cut along $I_{\mathrm{add}}$.
The lower and upper bracketing sums for $\Omega_{G_2}$ differ by $o(\lambda^{D/2})$.
For $\Omega_2$, we add the Dirichlet and Neumann counting functions of $R_{\mathrm{add}}$ to the lower and upper sums, respectively, and replace the mixed counting function of the first room by its Neumann counting function in the upper sum.
By estimate~\eqref{eq:reference-bound}, the latter replacement introduces an error of $O(\sqrt\lambda)$.
Moreover, by the estimates in the proofs of Lemmas~\ref{lem:passages} and~\ref{lem:roomstab}, we have
\[
 N_B(\lambda;R_{\mathrm{add}})
 =\frac{A_{\mathrm{add}}}{4\pi}\lambda+O(\sqrt\lambda),
 \qquad B\in\{\D,\mathrm N\}.
\]
Since $O(\sqrt\lambda)=o(\lambda^{D/2})$, the desired formula follows.
\end{proof}

By Proposition~\ref{prop:spectrum}, spectral scaling and meromorphic continuation, the second spectral coefficients of $\Omega_1$ and $\Omega_2$ are given by
\[
 \begin{aligned}
 c_1&\coloneqq \zeta_{G_1}(D/2)=\zeta_{(0,1)^2}(D/2),\\
 c_2&\coloneqq \zeta_{G_2}(D/2)
 =\frac{2}{D+2}\zeta_{(0,1)\times(0,2)}(D/2).
 \end{aligned}
\]
The strict inequality $c_1<c_2$ follows from Pollack--Pomerance~\cite[Section~4]{PP19}.
Moreover, the integral representation in the proof of Lemma~\ref{lem:spray} and the Dirichlet counting-function estimate in the proof of Lemma~\ref{lem:passages} imply that $\zeta_G(D/2)<0$ for every rectangle $G$.
Indeed, the integrand is non-positive and is strictly negative for $0<u<\lambda_1^{\D}(G)$.
Thus $c_1<c_2<0$, which establishes property~(\ref{prop:main-spectrum}) of Theorem~\ref{thm:main}.

\subsection{Computation of Minkowski contents}\label{sec:minkowski}
We verify property~(\ref{prop:main-minkowski}) of Theorem~\ref{thm:main}.
We first consider the construction for $G=(0,a)\times(0,b)$ with $a,b\ge1/2$.
We compare the interior parallel volumes of $\Omega_G$ and the disconnected room spray, and then estimate the exterior parallel volume.

\begin{lemma}\label{lem:interior}
For the disconnected room spray $\mathcal R_G$ defined in Section~\ref{sec:geometry}, there exists a constant $C_G<\infty$ such that for all $\varepsilon>0$,
\[
 \bigl||(\Omega_G)_{-\varepsilon}|-|(\mathcal R_G)_{-\varepsilon}|\bigr|
 \le C_G\varepsilon.
\]
\end{lemma}

\begin{proof}
Let $\mathcal U\coloneqq \mathcal R_G\cup\bigcup_{P\in\mathscr P_G}P$.
All rectangle boundaries lie in $\partial\mathcal U$, so the distance to that boundary inside any rectangle equals the distance to its own boundary.
The interior parallel volume of a passage $P$ is at most $\varepsilon\per(P)$. 
Consequently,
\[
 0\le |\mathcal U_{-\varepsilon}|-|(\mathcal R_G)_{-\varepsilon}|
 \le\varepsilon\sum_{P\in\mathscr P_G}\per(P).
\]
Since $\Omega_G=\mathcal U\cup W_G$ and $W_G\subset\partial\mathcal U$, the two sets have the same closure, and hence $\partial\Omega_G=\partial\mathcal U\setminus W_G$.
Since $W_G$ is a countable union of segments, we have $|W_G|=0$, so $|(\Omega_G)_{-\varepsilon}|\le|\mathcal U_{-\varepsilon}|$.
Let $x\in\mathcal U_{-\varepsilon}\setminus(\Omega_G)_{-\varepsilon}$ and let $R$ be the rectangle containing $x$.
Every nearest point $y\in\partial R$ to $x$ must lie in $W_G$, since otherwise $\dist(x,\partial\Omega_G)<\varepsilon$.
As $y$ lies in the relative interior of a side of $R$, the segment joining $x$ and $y$ is normal to that side.
Hence the lost points lie in inward strips of width $\varepsilon$ along the windows, on both sides of each window.
Their total area is at most $2\varepsilon\mathcal H^1(W_G)$.
By Lemma~\ref{lem:geometry}, we have $2\mathcal H^1(W_G)=\sum_{P\in\mathscr P_G}\per(P)$.
Thus both $|\mathcal U_{-\varepsilon}|-|(\mathcal R_G)_{-\varepsilon}|$ and $|\mathcal U_{-\varepsilon}|-|(\Omega_G)_{-\varepsilon}|$ are non-negative and bounded above by $\varepsilon\sum_{P\in\mathscr P_G}\per(P)$.
Consequently,
\[
 \bigl||(\Omega_G)_{-\varepsilon}|-|(\mathcal R_G)_{-\varepsilon}|\bigr|
 \le\varepsilon\sum_{P\in\mathscr P_G}\per(P),
\]
which proves the claim.
\end{proof}

\begin{lemma}\label{lem:exterior}
For every $\rho\in(2-D,1)$, we have
\[
 |(\partial\Omega_G)_\varepsilon\setminus\Omega_G|
 =O(\varepsilon^\rho)=o(\varepsilon^{2-D})
\]
as $\varepsilon\downarrow0$.
\end{lemma}

\begin{proof}
We let $K$ be the closure of the union of all $\partial H_n$, all interblock passage boundaries, and the horizontal segment joining the origin to $p_G$.
By Lemma~\ref{lem:geometry}, the sum of the perimeters of the $H_n$ and the interblock passages is finite.
The boundary of the passage between blocks $n$ and $n+1$ can be joined to the horizontal segment by a vertical segment of length at most $br_{n+1}$, and $\sum_n r_{n+1}<\infty$.
Traversing the horizontal segment from left to right, we make a round trip along each $\partial H_n$ and each interblock passage boundary, returning to the segment after each traversal.
The total length is finite, and the traversals accumulate only at $p_G$.
Thus $K$ is contained in the image of a rectifiable path ending at $p_G$.
Covering a path of length $L$ by at most $1+\lceil L/\varepsilon\rceil$ discs of radius $2\varepsilon$ gives
\[
 |K_\varepsilon|=O(\varepsilon)
\]
as $\varepsilon\downarrow0$.

We set $E_n\coloneqq H_n\setminus\mathcal R_G$.
Expanding $A_nB_n$ and using $d_n^{\mathrm{in}}\le r_n$ gives
\[
 |E_n|=A_nB_n-m_nab r_n^2\le Cm_nr_nd_n^{\mathrm{in}}.
\]
For $x\in(\partial\Omega_G)_\varepsilon\setminus(\Omega_G\cup K_\varepsilon)$, choose $z\in\partial\Omega_G$ with $\|x-z\|<\varepsilon$.
By inclusion~\eqref{eq:boundary-inclusion} and $z\notin K$, the point $z$ lies on a room or intrablock passage edge in some block $n$.
Necessarily $x\in H_n$, since otherwise $[x,z]$ meets $\partial H_n\subset K$ within distance $\varepsilon$ of $x$.
Since $x\notin\Omega_G$, we have $x\in E_n$.
The same segment argument shows that any boundary point within distance $\varepsilon$ of $x$ lies in that same block, since the blocks are disjoint.
Thus the exterior part outside $K_\varepsilon$ is covered by
\[
 F_{n,\varepsilon}\coloneqq E_n\cap
 \bigl((\partial\Omega_G)_\varepsilon
 \setminus(\Omega_G\cup K_\varepsilon)\bigr),
 \qquad n\ge1.
\]
If $\varepsilon\ge d_n^{\mathrm{in}}$, the above estimate for $|E_n|$ bounds $|F_{n,\varepsilon}|$ by $Cm_nr_nd_n^{\mathrm{in}}$.
If $\varepsilon<d_n^{\mathrm{in}}$, $F_{n,\varepsilon}$ lies in the edge neighbourhoods of the $m_n$ rooms and $m_n-1$ intrablock passages.
These have total perimeter at most $Cm_nr_n$ and at most $Cm_n$ vertices.
The neighbourhoods have combined area at most $C(\varepsilon m_nr_n+\varepsilon^2m_n)\le C\varepsilon m_nr_n$, since $\varepsilon<d_n^{\mathrm{in}}\le r_n$.
Hence we have
\[
 |(\partial\Omega_G)_\varepsilon\setminus\Omega_G|
 \le C\varepsilon+C\sum_{n\ge1}m_nr_n
 \min\{d_n^{\mathrm{in}},\varepsilon\}.
\]
For $\rho\in(2-D,1)$, we have $\min\{d_n^{\mathrm{in}},\varepsilon\} \le\varepsilon^\rho(d_n^{\mathrm{in}})^{1-\rho}$ and $\sum_n m_nr_n(d_n^{\mathrm{in}})^{1-\rho}<\infty$ by the factor $e^{-n^2}$ in $d_n^{\mathrm{in}}$.
The resulting bound $O(\varepsilon^\rho)$ is $o(\varepsilon^{2-D})$.
\end{proof}

\begin{proposition}\label{prop:content}
For the open set $\Omega_G$ constructed in Section~\ref{sec:geometry}, we have
\[
 \mathcal M(D;\partial\Omega_G)
 =\mathcal M^{\mathrm{full}}(D;\partial\Omega_G)
 =\frac{D}{2-D}\int_G\dist(x,\partial G)^{D-2}\,dx.
\]
For $i=1,2$, we also have
\[
 \mathcal M(D;\partial\Omega_i)
 =\mathcal M^{\mathrm{full}}(D;\partial\Omega_i)
 =\frac{2^{3-D}}{(D-1)(2-D)}.
\]
\end{proposition}

\begin{proof}
We first compute the interior Minkowski content of the disconnected room spray $\mathcal R_G$.
For $u>0$, we set
\[
 F(u)\coloneqq\sum_{\substack{j\ge1\\\ell_j<u}}\ell_j^2.
\]
By scaling and Tonelli's theorem, we obtain
\[
 |(\mathcal R_G)_{-\varepsilon}|
 =\int_G F\left(\frac{\varepsilon}{\dist(x,\partial G)}\right)dx.
\]
We show that
\[
 F(u)\sim\frac{D}{2-D}u^{2-D}
\]
as $u\downarrow0$.
By Lemma~\ref{lem:geometry}, we have $\ell_j=j^{-1/D}(1+o(1))$ as $j\to\infty$.
For every $\delta\in(0,1)$, we therefore have
\[
 (1-\delta)j^{-1/D}\le\ell_j\le(1+\delta)j^{-1/D}
\]
for all sufficiently large $j$.
Using the standard tail estimate
\[
 \sum_{j>x}j^{-2/D}\sim\frac{D}{2-D}x^{1-2/D}
 \qquad (x\to\infty),
\]
we bound the resulting sums and then let $\delta\downarrow0$.
This gives the asserted asymptotic for $F$.
By this asymptotic and $\sum_{j\ge1}\ell_j^2<\infty$, we also have
\[
 F(u)\le Cu^{2-D}
\]
for every $u>0$ and some constant $C<\infty$.
Since $G$ is a rectangle and $D-2>-1$, the function $x\mapsto\dist(x,\partial G)^{D-2}$ belongs to $L^1(G)$.
By the dominated convergence theorem, we obtain
\[
 \lim_{\varepsilon\downarrow0}
 \varepsilon^{D-2}|(\mathcal R_G)_{-\varepsilon}|
 =\frac{D}{2-D}\int_G\dist(x,\partial G)^{D-2}\,dx.
\]
By Lemma~\ref{lem:interior}, the same limit holds for $\Omega_G$ because $\varepsilon=o(\varepsilon^{2-D})$.
Lemma~\ref{lem:exterior} shows that the full parallel volume has the same leading term.
This proves the first formula.

We next compute the Minkowski contents for the two chosen generators.
For $G=(0,a)\times(0,b)$ with $0<a\le b$, the area of $\{x\in G:\dist(x,\partial G)>t\}$ is $(a-2t)(b-2t)$ for $0\le t\le a/2$.
Consequently, we obtain
\[
 \int_G\dist(x,\partial G)^{D-2}\,dx
 =\int_0^{a/2}t^{D-2}\bigl(2(a+b)-8t\bigr)\,dt.
\]
Direct integration gives
\[
 \int_G\dist(x,\partial G)^{D-2}\,dx
 =\frac{2^{2-D}a^{D-1}((2-D)a+Db)}{D(D-1)}.
\]
Substituting the dimensions of the two generators gives
\[
 \int_{G_1}\dist(x,\partial G_1)^{D-2}\,dx
 =\int_{G_2}\dist(x,\partial G_2)^{D-2}\,dx
 =\frac{2^{3-D}}{D(D-1)}.
\]
Hence, for $i=1,2$, we have
\[
 \mathcal M(D;\partial\Omega_{G_i})
 =\mathcal M^{\mathrm{full}}(D;\partial\Omega_{G_i})
 =\frac{2^{3-D}}{(D-1)(2-D)}.
\]

Since $\Omega_1=\Omega_{G_1}$, it remains to show that the addition of $R_{\mathrm{add}}$ does not change the interior and full Minkowski contents.
By the construction in Section~\ref{sec:geometry}, the symmetric difference of $\partial\Omega_2$ and $\partial\Omega_{G_2}$ is contained in a finite union $E$ of closed segments.
The symmetric difference of the two full boundary neighbourhoods is contained in $E_\varepsilon$, which has area $O(\varepsilon)$.
The same holds for the interior neighbourhoods inside $\Omega_{G_2}$.
For points in $R_{\mathrm{add}}$, the distance to $\partial\Omega_2$ is at least the distance to $\partial R_{\mathrm{add}}$.
Hence the additional interior strip has area at most $\varepsilon\per(R_{\mathrm{add}})$, and $I_{\mathrm{add}}$ has area zero.
Both parallel volumes therefore change by $O(\varepsilon)$.
Since $\varepsilon=o(\varepsilon^{2-D})$, the second formula follows.
\end{proof}

The positivity and finiteness of the contents in Proposition~\ref{prop:content} imply that both the interior and full Minkowski dimensions of $\partial\Omega_i$ are equal to $D$ for $i=1,2$.
This establishes property~(\ref{prop:main-minkowski}) of Theorem~\ref{thm:main}.

\subsection{Verification of the Jordan property}\label{sec:jordan}
We verify property~(\ref{prop:main-jordan}) of Theorem~\ref{thm:main}.
We first consider the construction for $G=(0,a)\times(0,b)$ with $a,b\ge1/2$.

\begin{proposition}\label{prop:jordan}
The boundaries $\partial\Omega_G$, $\partial\Omega_1$ and $\partial\Omega_2$ are simple closed curves, and
\[
 \dim_{\mathrm H}(\partial\Omega_G)
 =\dim_{\mathrm H}(\partial\Omega_1)
 =\dim_{\mathrm H}(\partial\Omega_2)=1.
\]
\end{proposition}
\begin{proof}
Let $U_n$ be the union of the rooms in the first $n$ blocks, their intrablock passages, the interblock passages between these blocks, and the corresponding windows.
Then $\Omega_G=\bigcup_{n\ge1}U_n$.
By construction, each $U_n$ is a polygonal Jordan domain.

It remains to examine the boundary near the accumulation point $p_G$.
Let $I_n$ be the closed end side of the passage to the next block on the exposed right side of the bottom-right room of block $n$.
Then $\partial U_{n+1}$ is obtained from $\partial U_n$ by replacing $I_n$ by a simple arc $\widetilde I_n$, with $I_{n+1}$ contained in $\widetilde I_n$ and disjoint from its endpoints.

Let $V_n$ be the smallest closed axis-parallel rectangle containing $p_G$ and all blocks $H_k$ with $k\ge n$.
By Lemma~\ref{lem:geometry}, the rectangles $V_n$ are nested and satisfy
\[
 \operatorname{diam}V_n\to0,
 \qquad
 \bigcap_{n\ge1}V_n=\{p_G\}.
\]
Moreover, by construction, we have
\[
 I_n\cup\widetilde I_n\cup(\Omega_G\setminus U_n)
 \subseteq V_n,
\]
and $p_G\in\partial\Omega_G\setminus\overline{U_n}$ for every $n\ge1$.

We set
\[
 C_n\coloneqq\partial U_n\setminus\operatorname{relint}I_n.
\]
Each $C_n$ is a simple arc, and $C_{n+1}$ is obtained from $C_n$ by attaching a simple arc at each of its endpoints.
In particular, we have $C_n\subseteq C_{n+1}$.
Since $\Omega_G$ and $U_n$ agree locally outside $V_n$, we have
\[
 \partial\Omega_G\setminus V_n
 =\partial U_n\setminus V_n
 =C_n\setminus V_n.
\]
Since the sets $C_n$ are increasing and $\bigcap_{n\ge1}V_n=\{p_G\}$, we obtain
\[
 \partial\Omega_G\setminus\{p_G\}
 =\bigcup_{n\ge1}C_n.
\]

We choose a homeomorphism $\gamma_1:[-1,1]\to C_1$ and extend it successively to homeomorphisms $\gamma_n:[-n,n]\to C_n$.
This defines a continuous bijection
\[
 \gamma:\R\to\partial\Omega_G\setminus\{p_G\}.
\]
Since $C_{n+1}\setminus C_n\subseteq V_n$ and $\operatorname{diam}V_n\to0$, we have
\[
 \lim_{t\to-\infty}\gamma(t)
 =\lim_{t\to+\infty}\gamma(t)
 =p_G.
\]
Hence $\gamma$ extends to a continuous bijection from the one-point compactification of $\R$, which is homeomorphic to $S^1$, onto $\partial\Omega_G$.
By compactness, this extension is a homeomorphism.
Hence $\partial\Omega_G$ is a simple closed curve.

By inclusion~\eqref{eq:boundary-inclusion}, $\partial\Omega_G$ is contained in a countable union of line segments and a singleton.
Since it also contains a non-degenerate line segment, we have
\[
 \dim_{\mathrm H}(\partial\Omega_G)=1.
\]

Since $\Omega_1=\Omega_{G_1}$, it remains to examine the effect of the area correction on $\Omega_2$.
By the construction in Section~\ref{sec:geometry}, the boundary $\partial\Omega_2$ is obtained from $\partial\Omega_{G_2}$ by replacing the common side segment of $R_{\mathrm{add}}$ and the first room by the other three sides of $R_{\mathrm{add}}$.
Since the new arc meets the unchanged boundary only at its endpoints, $\partial\Omega_2$ is also a simple closed curve.
Moreover, the boundary modification involves only finitely many line segments, and $\partial\Omega_2$ contains a non-degenerate line segment.
Hence $\dim_{\mathrm H}(\partial\Omega_2)=1$.
\end{proof}

\begin{proof}[Proof of Theorem~\ref{thm:main}]
By construction, $\Omega_1$ and $\Omega_2$ are bounded domains.
Property~(\ref{prop:main-jordan}) follows from Proposition~\ref{prop:jordan}.
Property~(\ref{prop:main-area}) was established in Section~\ref{sec:geometry}, property~(\ref{prop:main-minkowski}) in Section~\ref{sec:minkowski}, and property~(\ref{prop:main-spectrum}) in Section~\ref{sec:application}.
\end{proof}
\begin{remark}
With suitable modifications of the arguments above, the construction in this section also yields counterexamples to the modified Weyl--Berry conjecture when the lengths of the passages are set to zero while their widths remain unchanged.
The resulting domains are simply connected, but their boundaries are not Jordan curves because of the presence of slits.
\end{remark}

\begin{remark}
For the domains $\Omega_i$ constructed in this paper, we have
\[
 \lim_{\lambda\to\infty}
 \frac{\left|N_{\D}(\lambda;\Omega_i)
       -\frac{|\Omega_i|}{4\pi}\lambda\right|}
      {\lambda^{D/2}}
 =-c_i>0.
\]
Thus, these domains satisfy the inequality conjectured
by Lapidus~\cite[p.~521]{Lap91}
(see also~\cite[(1.4)]{LP96}), namely,
\[
 \left|N_{\D}(\lambda;\Omega_i)
       -\frac{|\Omega_i|}{4\pi}\lambda\right|
 \ge c\lambda^{D/2}
\]
for some $c>0$ and all sufficiently large $\lambda$.
To the best of the author's knowledge, the validity of the weaker conjecture for simply connected planar domains remains open.
\end{remark}
\medskip
\noindent\textbf{Acknowledgements.}
The author acknowledges support from the German Academic Exchange Service (DAAD).

\medskip
\noindent\textbf{Declaration of generative AI.}
During the preparation of this manuscript, ChatGPT (OpenAI) was used to improve the English language, assist with \LaTeX{} formatting, and create the figures.
The author reviewed and edited the content as needed and takes full responsibility for the manuscript.


\end{document}